\documentclass[11pt]{amsart}
\usepackage[T1]{fontenc}
\usepackage{lmodern}
\usepackage{amsmath,amssymb,mathrsfs}
\usepackage{graphicx}
\usepackage[hmargin=1.15in,vmargin=1.05in]{geometry}
\usepackage[hidelinks]{hyperref}
\usepackage{microtype}

\numberwithin{equation}{section}
\theoremstyle{plain}
\newtheorem{theorem}{Theorem}
\newtheorem{lemma}{Lemma}
\newtheorem{corollary}{Corollary}
\newtheorem{proposition}{Proposition}
\theoremstyle{remark}
\newtheorem{remark}{Remark}

\title[Landau-type theorems]{Landau-type theorems for harmonic mappings and solutions of elliptic equations}
\author{M. A. Borovikov}
\address{Faculty of Mechanics and Mathematics, Lomonosov Moscow State University, Moscow, Russia}
\email{misha.borovikov@gmail.com}
\thanks{This work was supported by the Russian Science Foundation, grant no.~24-11-00114, at Lomonosov Moscow State University.}
\date{}

\begin{document}
\begin{abstract}
We improve the known lower bounds for the radius of univalence and the radius of the schlicht disk for bounded harmonic mappings of the unit disk by refining Zhu's method and correcting an error in his proof. We also obtain lower bounds of improved asymptotic order when lower harmonics are absent from the boundary function. Furthermore, we establish Landau-type theorems for solutions of second-order elliptic equations with constant complex coefficients, using an integral representation due to Bagapsh.
\end{abstract}
\maketitle

\section{Introduction}
Let \(\mathbb D_r=\{z\in\mathbb C:|z|<r\}\) and \(\mathbb D=\mathbb D_1\). By Landau's classical theorem~\cite{Landau1926}, an analytic function \(f\) in \(\mathbb D\) satisfying
\[
f(0)=0,\qquad f'(0)=1,\qquad |f(z)|<M
\]
is univalent in \(\mathbb D_{\rho_0}\) and \(\mathbb D_{R_0}\subset f(\mathbb D_{\rho_0})\), where
\[
\rho_0=\frac{1}{M+\sqrt{M^2-1}},\qquad R_0=M\rho_0^2.
\]
Both bounds are sharp, as the following example shows:
\[
f(z)=\frac{Mz(1-Mz)}{M-z}.
\]
Given a class of mappings from \(\mathbb D\) into \(\mathbb C\), the \emph{radius of univalence} is the largest \(r\) such that every mapping in the class is univalent in \(\mathbb D_r\). The largest \(R\) for which \(\mathbb D_R\subset f(\mathbb D_r)\) for every mapping in the class is called the \emph{radius of the schlicht disk}, or the \emph{covering radius}.

Throughout the paper, harmonic mappings are understood to be complex-valued solutions of \(\Delta f=0\), not necessarily univalent. As usual, we write
\[
\partial_z=\frac12(\partial_x-i\partial_y),\qquad
\partial_{\bar z}=\frac12(\partial_x+i\partial_y),
\]
so that \(\Delta=4\partial_z\partial_{\bar z}\). With \(f_z=\partial_z f\) and \(f_{\bar z}=\partial_{\bar z}f\), set
\[
\lambda_f(z)=\bigl||f_z(z)|-|f_{\bar z}(z)|\bigr|
=\min_{\alpha\in\mathbb R}|e^{i\alpha}f_z(z)+e^{-i\alpha}f_{\bar z}(z)|.
\]

Landau-type theorems for bounded harmonic mappings go back to Chen, Gauthier, and Hengartner~\cite{ChenGauthierHengartner2000}. Their estimate for the radius of univalence was improved by Dorff and Nowak~\cite{DorffNowak2004}, and subsequently by Grigoryan~\cite{Grigoryan2006} and Huang~\cite{Huang2008}, independently. Liu~\cite{Liu2009} showed that if
\[
f(0)=0,\qquad \lambda_f(0)=1,\qquad |f(z)|<M,
\]
then \(f\) is univalent in \(\mathbb D_{r_{\mathrm{Liu}}}\), with
\[
r_{\mathrm{Liu}}=1-\sqrt{\frac{\sqrt{2M^2-2}}{1+\sqrt{2M^2-2}}},
\]
and \(f(\mathbb D_{r_{\mathrm{Liu}}})\) contains \(\mathbb D_{R_{\mathrm{Liu}}}\), where
\[
R_{\mathrm{Liu}}=r_{\mathrm{Liu}}-\sqrt{2M^2-2}\,\frac{r_{\mathrm{Liu}}^2}{1-r_{\mathrm{Liu}}}.
\]
For \(M=1\) the univalence bound is sharp and equals \(1\). We henceforth assume \(M>1\).

Under the stronger normalization
\[
f(0)=0,\qquad f_{\bar z}(0)=0,\qquad f_z(0)=1,\qquad |f(z)|<M,
\]
Kalaj, Ponnusamy, and Vuorinen~\cite{KalajPonnusamyVuorinen2014} obtained the bounds
\[
r_{\mathrm{KPV}}=1-\sqrt{\frac{4M}{4M+\pi}},\qquad
R_{\mathrm{KPV}}=r_{\mathrm{KPV}}-\frac{4M}{\pi}\frac{r_{\mathrm{KPV}}^2}{1-r_{\mathrm{KPV}}}.
\]
In particular, \(r_{\mathrm{KPV}}>r_{\mathrm{Liu}}\) for \(M>\pi/\sqrt{\pi^2-8}\approx 2.2976\).

Zhu~\cite{Zhu2015} used the Poisson integral representation to obtain a new estimate for the radius of univalence. We correct an error in his proof and refine his method to obtain improved bounds for both radii (Theorems~\ref{thm:L1} and~\ref{thm:L2}). In Section~5, we compare our estimates with those of Liu and of Kalaj, Ponnusamy, and Vuorinen. We also study the asymptotic behavior of these radii when lower harmonics are absent from the boundary function (Theorem~\ref{thm:missing}).

Landau-type theorems have been established for a variety of related classes, including \(\alpha\)-harmonic, biharmonic, polyharmonic, and log-polyharmonic mappings; see, e.g., \cite{AlluKumar2022,LiuLuoLuo2020,FuLuo2024,AlphaHarm2024}. Here we consider solutions of second-order elliptic equations with constant complex coefficients. More precisely, we consider the differential operator
\[
\mathcal L_\tau f:=\Delta f+4\tau\,\partial_z^2f,\qquad 0\le\tau<1.
\]
For these solutions we derive bounds for both radii (Theorem~\ref{thm:elliptic}) from an integral formula of Bagapsh~\cite{Bagapsh2016}.

The general estimate underlying our results is established in Section~2. In Sections~3 and~4 we derive and estimate the relevant kernels in the elliptic and harmonic cases, respectively. Section~5 contains the main theorems.

\section{A criterion for univalence and covering}

\begin{lemma}\label{lem:general}
Let \(0<r<1\) and let \(f\in C^1(\mathbb D)\) satisfy \(f(0)=0\) and \(\lambda_f(0)=1\). Suppose that \(F\in L^\infty[0,2\pi]\) and that, for \(z\in\mathbb D\) and \(\alpha\in\mathbb R\),
\begin{equation}\label{eq:general-repr}
e^{i\alpha}f_z(z)+e^{-i\alpha}f_{\bar z}(z)
=
e^{i\alpha}f_z(0)+e^{-i\alpha}f_{\bar z}(0)
+
\frac{1}{\pi}\int_0^{2\pi}\mathcal K(z,t,\alpha)F(t)\,dt,
\end{equation}
where \(\mathcal K(z,\cdot,\alpha)\in L^1[0,2\pi]\). Assume further that there is a nondecreasing function \(\Psi\) on \([0,\infty)\) such that, uniformly in \(\alpha\), for \(|z|\le r\),
\begin{equation}\label{eq:Psi-bound}
\left|\int_0^{2\pi}\mathcal K(z,t,\alpha)F(t)\,dt\right|\le\Psi(|z|).
\end{equation}
Then for any \(z_1,z_2\in\mathbb D_r\),
\begin{equation}\label{eq:general-difference}
|f(z_1)-f(z_2)|
\ge
|z_1-z_2|\left(1-\frac{\Psi(r)}{\pi}\right).
\end{equation}

Moreover, for \(|z|=\rho\le r\),
\begin{equation}\label{eq:general-radial}
|f(z)|
\ge
\rho-\frac{1}{\pi}\int_0^\rho \Psi(s)\,ds.
\end{equation}
In particular, if \(f\) is univalent in \(\mathbb D_r\) and
\begin{equation}\label{eq:covering-condition}
R(r):=r-\frac{1}{\pi}\int_0^r\Psi(s)\,ds>0,
\end{equation}
then \(f(\mathbb D_r)\) contains the disk \(|w|<R(r)\).
\end{lemma}

\begin{remark}
For each of the kernels considered below, we choose \(r\) so that \(\Psi(s)<\pi\) for \(0\le s<r\). In particular, \(R(r)>0\).
\end{remark}

\begin{proof}
Set \(C(\alpha)=e^{i\alpha}f_z(0)+e^{-i\alpha}f_{\bar z}(0)\). By the normalization, \(|C(\alpha)|\ge1\). For distinct \(z_1,z_2\in\mathbb D_r\), let \(\alpha=\arg(z_2-z_1)\) and \(z(s)=z_1+s(z_2-z_1)\), \(0\le s\le1\). Integrating~\eqref{eq:general-repr} along this segment, we obtain
\[
\frac{f(z_2)-f(z_1)}{|z_2-z_1|}
=C(\alpha)+\frac1\pi\int_0^1\int_0^{2\pi}
\mathcal K(z(s),t,\alpha)F(t)\,dt\,ds.
\]
It follows from~\eqref{eq:Psi-bound} and the monotonicity of \(\Psi\) that
\[
\frac{|f(z_2)-f(z_1)|}{|z_2-z_1|}
\ge 1-\frac1\pi\int_0^1\Psi(|z(s)|)\,ds
\ge 1-\frac{\Psi(r)}\pi,
\]
which proves~\eqref{eq:general-difference}. In particular, \(f\) is univalent in \(\mathbb D_r\) whenever \(\Psi(s)<\pi\) for every \(s<r\).

For the radial estimate, integrate~\eqref{eq:general-repr} along \(z=se^{i\alpha}\), \(0\le s\le\rho\). Since \(f(0)=0\),
\[
f(\rho e^{i\alpha})=\rho C(\alpha)+\frac1\pi\int_0^\rho\int_0^{2\pi}
\mathcal K(se^{i\alpha},t,\alpha)F(t)\,dt\,ds.
\]
Another application of~\eqref{eq:Psi-bound} gives~\eqref{eq:general-radial}.

If \(f\) is univalent in \(\mathbb D_r\), the covering assertion follows from \eqref{eq:general-radial} with \(\rho=r\).
\end{proof}

\section{Integral representation for solutions of elliptic equations}

We begin by differentiating Bagapsh's integral representation~\cite{Bagapsh2016} to put it in the form required by Lemma~\ref{lem:general}.

\begin{lemma}\label{lem:kernel}
Let \(0<\tau<1\) and let \(f\) be a solution of \(\mathcal L_\tau f=0\) with a continuous boundary function \(h\), given by Bagapsh's integral formula~\cite{Bagapsh2016}:
\begin{equation*}
f(z)=\frac{1}{2\pi}\int_0^{2\pi} h(e^{it})\,
\frac{(1-|z|^2)(e^{it}+\tau e^{-it})}
{(\zeta_\tau - z_\tau)(e^{-it}-\bar z)(e^{it}+\tau\bar z)}\,dt,
\end{equation*}
where \(z_\tau=z-\tau\bar z\) and \(\zeta_\tau=e^{it}-\tau e^{-it}\).
Then, for every \(\alpha\in\mathbb R\) and \(z\in\mathbb D\),
\begin{equation}\label{eq:main}
e^{i\alpha}f_z(z)+e^{-i\alpha}f_{\bar z}(z)
=
e^{i\alpha}f_z(0)+e^{-i\alpha}f_{\bar z}(0)
+
\frac{1}{\pi}\int_0^{2\pi} B_\tau(z,t,\alpha)\,F(t)\,dt,
\end{equation}
where \(F(t)=h(e^{it})\) and
\begin{equation}\label{eq:Btau}
\begin{aligned}
B_\tau(z,t,\alpha)
:=&
\frac{1}{2}\Bigg[
e^{i\alpha}\left(Q(z)U(z)-Q(0)U(0)\right)
\\
&\quad +
e^{-i\alpha}\left(Q(z)V(z)-Q(0)V(0)\right)
\Bigg],
\end{aligned}
\end{equation}
with
\begin{equation*}
Q(z)=
\frac{e^{it}+\tau e^{-it}}
{(\zeta_\tau-z_\tau)(e^{-it}-\bar z)(e^{it}+\tau\bar z)},
\end{equation*}
\begin{equation*}
U(z)= -\bar z + \frac{1-z\bar z}{\zeta_\tau-z_\tau},
\end{equation*}
\begin{equation*}
V(z)= -z + (1-z\bar z)\left(
-\frac{\tau}{\zeta_\tau-z_\tau}
+\frac{1}{e^{-it}-\bar z}
-\frac{\tau}{e^{it}+\tau\bar z}
\right).
\end{equation*}
\end{lemma}

\begin{proof}
Write the kernel of the integral representation
\[
\mathcal P_\tau(z,t)
=
\frac{(1-|z|^2)(e^{it}+\tau e^{-it})}
{(\zeta_\tau-z_\tau)(e^{-it}-\bar z)(e^{it}+\tau\bar z)}
\]
in the form
\[
\mathcal P_\tau(z,t)=(1-z\bar z)Q(z).
\]
Set
\[
A_1=\frac{1}{\zeta_\tau-z_\tau},
\qquad
A_2=\frac{1}{e^{-it}-\bar z},
\qquad
A_3=\frac{1}{e^{it}+\tau\bar z}.
\]
Then \(Q(z)=(e^{it}+\tau e^{-it})A_1A_2A_3\). Since \(\frac{\partial}{\partial z}A_1=A_1^2\), we have
\begin{equation}\label{derqz}
Q_z=(e^{it}+\tau e^{-it})A_1^2A_2A_3=Q A_1.
\end{equation}
Hence
\[
\frac{\partial}{\partial z}\mathcal P_\tau
=
-\bar z Q+(1-z\bar z)Q_z
=
Q\left(-\bar z+\frac{1-z\bar z}{\zeta_\tau-z_\tau}\right)
=
Q(z)U(z).
\]

Logarithmic differentiation with respect to \(\bar z\) gives
\begin{equation}\label{derqzbar}
\frac{Q_{\bar z}}{Q}
=
-\frac{\tau}{\zeta_\tau-z_\tau}
+
\frac{1}{e^{-it}-\bar z}
-
\frac{\tau}{e^{it}+\tau\bar z}
=
-\tau A_1+A_2-\tau A_3.
\end{equation}
Consequently,
\[
\frac{\partial}{\partial\bar z}\mathcal P_\tau
=
-zQ+(1-z\bar z)Q_{\bar z}
=
Q(z)V(z).
\]
The representation~\eqref{eq:main} follows by differentiation under the integral sign and subtraction of the directional derivative at the origin.
\end{proof}

To estimate the Taylor coefficients of \(B_\tau\), we use the following elementary estimate.

\begin{lemma}\label{lem:product}
Let
\[
A(x)=\sum_{m=0}^\infty a_m x^m,\qquad
B(x)=\sum_{n=0}^\infty b_n x^n
\]
be formal power series with \(|a_m|\le f(m)\) and \(|b_n|\le g(n)\), where \(f\) and \(g\) are nondecreasing. Then the coefficients of the Cauchy product \(A(x)B(x)=\sum_{k=0}^\infty c_k x^k\) satisfy
\begin{equation*}
|c_k| \le \sum_{j=0}^k f(j)g(k-j) \le (k+1) f(k) g(k).
\end{equation*}
\end{lemma}

\begin{proof}
Since \(c_k=\sum_{j=0}^k a_jb_{k-j}\),
\[
|c_k| \le \sum_{j=0}^k |a_j|\,|b_{k-j}| \le \sum_{j=0}^k f(j)g(k-j).
\]
By monotonicity, \(f(j)\le f(k)\) and \(g(k-j)\le g(k)\). Thus
\[
|c_k| \le (k+1)f(k)g(k).
\]
\end{proof}

\begin{proposition}\label{prop:c1-expansion}
Let \(0<\tau<1\) and set \(\rho_0=\frac{(1-\tau)^2}{4(1+\tau)^2}\). For \(z=\rho e^{i\theta}\) with \(0\le\rho\le\rho_0\), the kernel admits the expansion
\begin{equation*}
B_\tau(z,t,\alpha)=\sum_{n=1}^\infty c_n(\tau,t,\theta,\alpha)\,\rho^n,
\end{equation*}
where
\begin{equation*}
|c_n(\tau,t,\theta,\alpha)| \le C_1\,n^3\left(\frac{1+\tau}{1-\tau}\right)^{2n},
\qquad
C_1=\frac{32(1+\tau)}{(1-\tau)^2}.
\end{equation*}
The coefficient \(c_1\) is given by
\begin{equation}\label{eq:c1}
\begin{aligned}
c_1(\tau,t,\theta,\alpha)
&=
Q(0)
\Bigg[
e^{i\alpha}
\frac{e^{i\theta}-\tau e^{-i\theta}}{\zeta_\tau^2}
\\
&\qquad\qquad
+
e^{-i\alpha}
\left(
-\tau\frac{e^{i\theta}}{\zeta_\tau^2}
+
e^{-i\theta}
\left(
e^{2it}
-2\tau
+\tau^2e^{-2it}
+
\frac{\tau^2}{\zeta_\tau^2}
\right)
\right)
\Bigg],
\end{aligned}
\end{equation}
where \(\zeta_\tau=e^{it}-\tau e^{-it}\).
In particular,
\begin{equation*}
c_1(\tau,t,\theta,\alpha) = 2\cos(\alpha+\theta-2t) + \tau R_1(\tau,t,\theta,\alpha),
\qquad
|R_1(\tau,t,\theta,\alpha)| \le \frac{9}{(1-\tau)^3}.
\end{equation*}
Consequently,
\begin{equation}\label{eq:c1-L1}
\int_0^{2\pi}|c_1(\tau,t,\theta,\alpha)|\,dt \le 8+18\pi\,\frac{\tau}{(1-\tau)^3}.
\end{equation}
\end{proposition}

\begin{proof}
We retain the notation of Lemma~\ref{lem:kernel}. Recall that
\[
B_\tau = \frac{1}{2}\big[ e^{i\alpha}(QU-Q(0)U(0)) + e^{-i\alpha}(QV-Q(0)V(0)) \big].
\]
Put \(q=\frac{1+\tau}{1-\tau}\). For \(|z|=\rho\le\rho_0\), expand the factors in geometric series:
\[
A_1=\sum_{m=0}^\infty \frac{(z-\tau\bar z)^m}{\zeta_\tau^{m+1}},
\qquad
A_2=\sum_{m=0}^\infty \frac{\bar z^m}{e^{-it(m+1)}},
\qquad
A_3=\sum_{m=0}^\infty (-\tau)^m\frac{\bar z^m}{e^{it(m+1)}}.
\]
Since \(|\zeta_\tau|\ge1-\tau\) and \(|z-\tau\bar z|\le(1+\tau)\rho\), the coefficient of \(\rho^m\) in \(A_1\) is bounded in modulus by
\[
\frac{(1+\tau)^m}{(1-\tau)^{m+1}}
=
\frac{1}{1-\tau}q^m.
\]
For \(A_2\) and \(A_3\) the corresponding bound is \(1\).

Two applications of Lemma~\ref{lem:product} show that the coefficients of \(A_1A_2A_3\) are bounded in modulus by
\[
\frac{(m+1)^2}{1-\tau}q^m.
\]
Writing \(Q=\sum_{m\ge0}q_m\rho^m\) and using \(|e^{it}+\tau e^{-it}|\le1+\tau\), we obtain
\[
|q_m| \le (1+\tau)\frac{(m+1)^2}{1-\tau}q^m.
\]
For \(U=-\bar z+(1-\rho^2)A_1=\sum_{m\ge0}u_m\rho^m\), we have
\[
|u_m| \le \frac{2}{1-\tau}q^m.
\]
Likewise, for \(V=-z+(1-\rho^2)(-\tau A_1+A_2-\tau A_3)=\sum_{m\ge0}v_m\rho^m\),
\[
|v_m| \le \frac{6}{1-\tau}q^m.
\]

Applying Lemma~\ref{lem:product} to \(QU=\sum w_m^{(1)}\rho^m\) and \(QV=\sum w_m^{(2)}\rho^m\), we obtain
\[
|w_m^{(1)}| \le \frac{2(1+\tau)}{(1-\tau)^2}(m+1)^3q^{2m},
\qquad
|w_m^{(2)}| \le \frac{6(1+\tau)}{(1-\tau)^2}(m+1)^3q^{2m}.
\]
It follows from the definition of \(B_\tau\) that
\[
|c_m| \le \frac12\left(\frac{2(1+\tau)}{(1-\tau)^2}+\frac{6(1+\tau)}{(1-\tau)^2}\right)(m+1)^3q^{2m}
= \frac{4(1+\tau)}{(1-\tau)^2}(m+1)^3q^{2m}.
\]
Since \((m+1)^3\le8m^3\) for \(m\ge1\), we may take
\[
|c_n|\le C_1n^3q^{2n},
\qquad
C_1=\frac{32(1+\tau)}{(1-\tau)^2}.
\]

To compute \(c_1\), differentiate at \(\rho=0\):
\[
c_1
=
\frac12\Bigl\{
e^{i\alpha}\left[e^{i\theta}(QU)_z(0)+e^{-i\theta}(QU)_{\bar z}(0)\right]
+
e^{-i\alpha}\left[e^{i\theta}(QV)_z(0)+e^{-i\theta}(QV)_{\bar z}(0)\right]
\Bigr\}.
\]
With \(Q_0=Q(0)=\frac{1+\tau e^{-2it}}{1-\tau e^{-2it}}\) and \(\zeta_\tau=e^{it}-\tau e^{-it}\), identities~\eqref{derqz} and~\eqref{derqzbar} give
\[
Q_z(0)=\frac{Q_0}{\zeta_\tau},
\qquad
Q_{\bar z}(0)=Q_0\left(\zeta_\tau-\frac{\tau}{\zeta_\tau}\right).
\]
Since \(U(0)=\frac{1}{\zeta_\tau}\), \(U_z(0)=\frac{1}{\zeta_\tau^2}\), and \(U_{\bar z}(0)=-1-\frac{\tau}{\zeta_\tau^2}\), we obtain
\[
(QU)_z(0)=\frac{2Q_0}{\zeta_\tau^2},
\qquad
(QU)_{\bar z}(0)=-\frac{2\tau Q_0}{\zeta_\tau^2}.
\]
Similarly, since \(V(0)=\zeta_\tau-\frac{\tau}{\zeta_\tau}\), \(V_z(0)=-1-\frac{\tau}{\zeta_\tau^2}\), and \(V_{\bar z}(0)=e^{2it}+\tau^2e^{-2it}+\frac{\tau^2}{\zeta_\tau^2}\), we obtain
\[
(QV)_z(0)=-\frac{2\tau Q_0}{\zeta_\tau^2},
\qquad
(QV)_{\bar z}(0)=2Q_0\left(e^{2it}-2\tau+\tau^2e^{-2it}+\frac{\tau^2}{\zeta_\tau^2}\right).
\]
Substitution yields~\eqref{eq:c1}.

To estimate \(R_1\), set
\[
D=1-\tau e^{-2it},
\qquad
G=\frac{1+\tau e^{-2it}}{D^3}.
\]
Then
\[
\zeta_\tau=e^{it}D,
\qquad
\frac{Q_0}{\zeta_\tau^2}=e^{-2it}G.
\]

Write the first term of~\eqref{eq:c1} as
\[
T_1=e^{i\alpha}e^{-2it}G\bigl(e^{i\theta}-\tau e^{-i\theta}\bigr),
\]
with value at \(\tau=0\)
\[
T_{1,0}=e^{i\alpha}e^{i\theta}e^{-2it}.
\]
Since
\[
G=1+\sum_{n=1}^\infty (n+1)^2\tau^n e^{-2int},
\]
we have
\[
|G|\le\sum_{n=0}^\infty (n+1)^2\tau^n=\frac{1+\tau}{(1-\tau)^3},
\]
and
\[
\frac{|G-1|}{\tau}
\le
\sum_{n=1}^\infty (n+1)^2\tau^{n-1}
=
\frac{4-3\tau+\tau^2}{(1-\tau)^3}.
\]
Hence
\[
\frac{|T_1-T_{1,0}|}{\tau}
\le
\frac{|G-1|}{\tau}+|G|
\le
\frac{5-2\tau+\tau^2}{(1-\tau)^3}.
\]

For the second term we have
\[
T_2=
e^{-i\alpha}(1+\tau e^{-2it})
\left[
-\frac{\tau e^{-2it}e^{i\theta}}{D^3}
+
e^{-i\theta}
\left(
e^{2it}D+\frac{\tau^2e^{-2it}}{D^3}
\right)
\right],
\]
and at \(\tau=0\),
\[
T_{2,0}=e^{-i\alpha}e^{-i\theta}e^{2it}.
\]
Using \(|D|\ge1-\tau\) and \(|1+\tau e^{-2it}|\le1+\tau\), we obtain
\[
\frac{|T_2-T_{2,0}|}{\tau}
\le
\frac{1+\tau}{(1-\tau)^3}
+
\tau
+
\frac{\tau(1+\tau)}{(1-\tau)^3}.
\]

Adding the two bounds gives
\[
\frac{|c_1-2\cos(\alpha+\theta-2t)|}{\tau}
\le
\frac{5-2\tau+\tau^2}{(1-\tau)^3}
+
\frac{1+\tau}{(1-\tau)^3}
+
\tau
+
\frac{\tau(1+\tau)}{(1-\tau)^3}
\le
\frac{9}{(1-\tau)^3}.
\]
Thus
\[
c_1=2\cos(\alpha+\theta-2t)+\tau R_1,
\qquad
|R_1|\le\frac{9}{(1-\tau)^3}.
\]
Integration in \(t\) now gives~\eqref{eq:c1-L1}, since \(\int_0^{2\pi}|2\cos(\alpha+\theta-2t)|\,dt=8\).
\end{proof}

\begin{corollary}\label{cor:B-integral}
Let \(\|F\|_\infty\le M\). Then for \(0<\rho\le\rho_0\),
\begin{equation*}
\int_0^{2\pi}|B_\tau(z,t,\alpha)|\,|F(t)|\,dt \le M\left(A(\tau)\rho+C_\tau\rho^2\right),
\end{equation*}
where
\begin{equation*}
A(\tau):=8+18\pi\,\frac{\tau}{(1-\tau)^3},
\qquad
C_\tau = 64\pi\kappa\,\frac{(1+\tau)^5}{(1-\tau)^6},
\end{equation*}
and \(\kappa=\sum_{m=0}^\infty (m+2)^3/4^m\) is an absolute constant.
\end{corollary}

\begin{proof}
It suffices to bound the \(L^1\)-norm of \(B_\tau\). By~\eqref{eq:c1-L1}, the linear term contributes at most \(A(\tau)\rho\). For the higher-order terms, Proposition~\ref{prop:c1-expansion} gives
\[
\sum_{n=2}^\infty\int_0^{2\pi}|c_n|\rho^n\,dt
\le
\left(2\pi C_1\sum_{n=2}^\infty n^3q^{2n}\rho_0^{\,n-2}\right)\rho^2.
\]
Since \(\rho_0=\frac{1}{4q^2}\),
\[
\sum_{n=2}^\infty n^3q^{2n}\rho_0^{\,n-2}
=
q^4\kappa.
\]
The asserted estimate follows upon substitution of \(C_1\) and \(q\).
\end{proof}

\begin{remark}
The constant \(\kappa\) can be evaluated explicitly: \(\kappa=\frac{596}{27}\).
\end{remark}

\begin{remark}\label{rem:tau0}
At \(\tau=0\), Lemma~\ref{lem:kernel} recovers Zhu's representation~\cite{Zhu2015}:
\begin{equation}\label{eq:zhu}
e^{i\alpha}f_z(z)+e^{-i\alpha}f_{\bar z}(z)
=
e^{i\alpha}f_z(0)+e^{-i\alpha}f_{\bar z}(0)
+
\frac{1}{\pi}\int_0^{2\pi}
\operatorname{Re}\left\{e^{i\alpha}A(z,t)\right\}F(t)\,dt,
\end{equation}
where
\begin{equation}\label{eq:A-expansion}
A(z,t)=\frac{2z-e^{-it}z^2}{(e^{it}-z)^2}
=
\sum_{n=1}^\infty (n+1)\rho^n e^{i(n\theta-(n+1)t)},
\qquad z=\rho e^{i\theta}.
\end{equation}
Thus the harmonic kernel is
\begin{equation}\label{eq:B0}
B_0(z,t,\alpha)
=
\operatorname{Re}\left\{e^{i\alpha}A(z,t)\right\}.
\end{equation}
\end{remark}

\begin{proof}
Indeed, \(Q(z)U(z)-Q(0)U(0)=A(z,t)\), and \(Q(z)V(z)-Q(0)V(0)\) is its complex conjugate.
\end{proof}

\section{Bounds for the harmonic kernel}

We estimate the \(L^1\)- and \(L^2\)-norms of \(B_0\). The following inequality allows us to treat the first two Fourier modes together rather than estimating them separately.

\begin{lemma}\label{lem:two-harmonics}
For every \(0<\rho\le1/2\) and \(\varphi\in\mathbb R\),
\begin{equation*}
\int_0^{2\pi} \left| 2\rho\cos(\varphi-2t)+3\rho^2\cos(\varphi-3t) \right|dt \le 8\rho+8\rho^2.
\end{equation*}
\end{lemma}

\begin{proof}
Write \(S(t)=2\rho\cos(\varphi-2t)+3\rho^2\cos(\varphi-3t)\). The addition formula gives
\[
S(t)=(2\rho+3\rho^2\cos t)\cos(\varphi-2t)
+3\rho^2\sin(\varphi-2t)\sin t.
\]
As \(2\rho+3\rho^2\cos t>0\) for \(0<\rho\le1/2\),
\[
\int_0^{2\pi}|S(t)|\,dt\le 2\rho I_1+3\rho^2 I_2+3\rho^2 I_3(\varphi),
\]
where
\begin{align*}
I_1&=\int_0^{2\pi}|\cos(\varphi-2t)|\,dt=4,\\
I_2&=\int_0^{2\pi}|\cos(\varphi-2t)|\cos t\,dt=0,\\
I_3(\varphi)&=\int_0^{2\pi}|\sin(\varphi-2t)|\,|\sin t|\,dt.
\end{align*}
The second integral vanishes because its integrand changes sign under \(t\mapsto t+\pi\). Since \(I_3\) is even and \(\pi\)-periodic, it suffices to consider \(0\le\varphi\le\pi/2\). Direct integration gives
\begin{equation}\label{eq:I-phi}
I_3(\varphi)=\frac83\left(\sin\frac{\varphi}{2}+\cos\frac{\varphi}{2}-\frac12\sin\varphi\right).
\end{equation}
On this interval,
\[
I_3'(\varphi)=\frac43\left(\cos\frac{\varphi}{2}-\sin\frac{\varphi}{2}\right)
\left(1-\cos\frac{\varphi}{2}-\sin\frac{\varphi}{2}\right)\le0.
\]
Hence \(I_3(\varphi)\le I_3(0)=8/3\), which gives the required bound.
\end{proof}

\begin{lemma}\label{lem:L1-bound}
For \(z=\rho e^{i\theta}\) with \(0\le\rho\le1/2\) and any \(\alpha\in\mathbb R\),
\begin{equation}\label{eq:L1-bound}
\int_0^{2\pi} \left| B_0(z,t,\alpha) \right|dt \le 4\frac{2\rho-\rho^2}{(1-\rho)^2}-4\rho^2.
\end{equation}
If, in addition, \(\|F\|_\infty\le M\), then
\begin{equation*}
\int_0^{2\pi} \left| B_0(z,t,\alpha) \right|\,|F(t)|\,dt
\le
M\left(4\frac{2\rho-\rho^2}{(1-\rho)^2}-4\rho^2\right).
\end{equation*}
\end{lemma}

\begin{proof}
By~\eqref{eq:A-expansion} and~\eqref{eq:B0}, a change of variable \(t\mapsto t+\theta\) reduces the problem to estimating the \(L^1\)-norm of
\[
\sum_{n=1}^\infty(n+1)\rho^n\cos(\varphi-(n+1)t),\qquad \varphi=\alpha-\theta.
\]
Apply Lemma~\ref{lem:two-harmonics} to the sum of the first two terms and the triangle inequality to the remaining terms. This gives
\begin{align*}
\int_0^{2\pi}|B_0|\,dt
&\le 8\rho+8\rho^2+4\sum_{n=3}^\infty(n+1)\rho^n\\
&=4\sum_{n=1}^\infty(n+1)\rho^n-4\rho^2\\
&=4\frac{2\rho-\rho^2}{(1-\rho)^2}-4\rho^2.
\end{align*}
The second assertion follows immediately.
\end{proof}

\begin{remark}
Sharper bounds for the two radii may be obtained by improving the estimate of the integral
\[
\int_0^{2\pi}\left|\sum_{n=1}^\infty(n+1)\rho^n\cos(\varphi-(n+1)t)\right|\,dt
\]
uniformly in \(\varphi\).
\end{remark}

\begin{lemma}\label{lem:L2-bound}
For \(z=\rho e^{i\theta}\in\mathbb D\) and any \(\alpha\in\mathbb R\),
\begin{equation}\label{eq:L2-norm}
\left\| B_0(z,\cdot,\alpha) \right\|_2^2 = \pi\,\frac{\rho^2(4-3\rho^2+\rho^4)}{(1-\rho^2)^3}.
\end{equation}
In particular, if \(\|F\|_\infty\le M\), then
\begin{equation}\label{eq:L2-bound}
\left| \int_0^{2\pi} B_0(z,t,\alpha)F(t)\,dt \right| \le \sqrt{2\pi}\,M\,\left\| B_0(z,\cdot,\alpha)\right\|_2.
\end{equation}
\end{lemma}

\begin{proof}
By orthogonality of the Fourier modes,
\[
\|B_0\|_2^2=\pi\sum_{n=1}^\infty(n+1)^2\rho^{2n}
=\pi\frac{\rho^2(4-3\rho^2+\rho^4)}{(1-\rho^2)^3}.
\]
Inequality~\eqref{eq:L2-bound} follows from the Cauchy--Schwarz inequality and \(\|F\|_2\le\sqrt{2\pi}M\).
\end{proof}

\begin{lemma}\label{lem:missing-harmonics}
Let \(K\ge1\) be an integer, \(z=\rho e^{i\theta}\), and \(F\in L^\infty[0,2\pi]\) with \(\|F\|_\infty\le M\). Set
\[
S_K(z,t,\alpha)=\sum_{n=1}^{K-1}(n+1)\rho^n\cos(\alpha+n\theta-(n+1)t).
\]
Then for \(0\le\rho\le1/2\),
\begin{equation*}
\int_0^{2\pi} \left| B_0(z,t,\alpha)-S_K(z,t,\alpha) \right|dt \le C_{K,1}\rho^K,
\qquad
C_{K,1}=8K+16.
\end{equation*}
If, in addition, \(\int_0^{2\pi}F(t)e^{ikt}\,dt=0\) for all integers \(k\) with \(2\le|k|\le K\), then
\begin{equation*}
\left| \int_0^{2\pi}B_0(z,t,\alpha)F(t)\,dt \right| \le M C_{K,1}\rho^K.
\end{equation*}
\end{lemma}

\begin{proof}
By~\eqref{eq:A-expansion} and~\eqref{eq:B0},
\begin{align*}
\int_0^{2\pi}|B_0-S_K|\,dt
&\le 4\sum_{n=K}^\infty(n+1)\rho^n\\
&=4\rho^K\sum_{m=0}^\infty(m+K+1)\rho^m
\le (8K+16)\rho^K,
\end{align*}
since \(\rho\le1/2\). Under the additional assumption on the Fourier coefficients of \(F\), we have \(\int_0^{2\pi}S_KF\,dt=0\). It follows that
\[
\left|\int_0^{2\pi}B_0F\,dt\right|
=\left|\int_0^{2\pi}(B_0-S_K)F\,dt\right|
\le MC_{K,1}\rho^K.
\]
\end{proof}

\section{Landau-type theorems}

We first treat the elliptic case and then turn to bounded harmonic mappings.

\begin{theorem}\label{thm:elliptic}
Let \(0<\tau<1\) and let \(f\) be a solution of \(\mathcal L_\tau f=0\) as in Lemma~\ref{lem:kernel}, with \(\|h\|_\infty\le M\), \(f(0)=0\), and \(\lambda_f(0)=1\). Assume that
\[
M\ge M_0(\tau):=\frac{\pi}{\rho_0\left(C_{\tau}\rho_0+A(\tau)\right)}.
\]
Then \(f\) is univalent in \(\mathbb D_{r_0}\), where
\begin{equation}\label{eq:r0-elliptic}
r_0 = \frac{-A(\tau)+\sqrt{A(\tau)^2+\frac{4C_\tau\pi}{M}}}{2C_\tau}.
\end{equation}
Moreover, \(\mathbb D_{R_0}\subset f(\mathbb D_{r_0})\), where
\begin{equation}\label{eq:R0-elliptic}
R_0 = r_0-\frac{M}{\pi}\left(\frac{A(\tau)r_0^2}{2}+\frac{C_\tau r_0^3}{3}\right)
= r_0\,\frac{\frac12 A(\tau)+\frac23 C_\tau r_0}{A(\tau)+C_\tau r_0}.
\end{equation}
\end{theorem}

\begin{proof}
By Corollary~\ref{cor:B-integral}, Lemma~\ref{lem:general} applies with
\[
\Psi(s)=M(A(\tau)s+C_\tau s^2),\qquad 0\le s\le\rho_0.
\]
The function \(\Psi\) is strictly increasing, and \(M\ge M_0(\tau)\) ensures that \(\Psi(\rho_0)\ge\pi\). Thus the equation \(\Psi(r_0)=\pi\) has a unique positive root \(r_0\le\rho_0\), given by~\eqref{eq:r0-elliptic}. Lemma~\ref{lem:general} yields univalence in \(\mathbb D_{r_0}\) and the covering radius
\[
R_0=r_0-\frac1\pi\int_0^{r_0}\Psi(s)\,ds
=r_0-\frac M\pi\left(\frac{A(\tau)r_0^2}{2}+\frac{C_\tau r_0^3}{3}\right).
\]
The second expression in~\eqref{eq:R0-elliptic} follows from \(A(\tau)r_0+C_\tau r_0^2=\pi/M\).
\end{proof}

For a bounded harmonic mapping \(f\), let \(F\) denote its radial boundary values, which exist almost everywhere by Fatou's theorem. Then
\begin{equation}\label{eq:fatou-poisson}
f(z)=\frac{1}{2\pi}\int_0^{2\pi}
\frac{1-|z|^2}{|e^{it}-z|^2}\,F(t)\,dt.
\end{equation}
In particular, \(\|F\|_\infty\le M\) whenever \(|f(z)|<M\) in \(\mathbb D\). We can therefore apply the estimates of Section~4.

\begin{theorem}\label{thm:L1}
Let \(f\) be a harmonic mapping of \(\mathbb D\) with \(f(0)=0\), \(\lambda_f(0)=1\), and \(|f(z)|<M\). Then \(f\) is univalent in \(\mathbb D_{r_1}\), where \(r_1\in(0,1/2]\) is the unique root of
\begin{equation}\label{eq:L1-radius-equation}
\frac{2r-2r^2+2r^3-r^4}{(1-r)^2} = \frac{\pi}{4M}.
\end{equation}
Moreover, \(\mathbb D_{R_1}\subset f(\mathbb D_{r_1})\), where
\begin{equation}\label{eq:R-L1}
R_1 = r_1 - \frac{4M}{\pi} \left( \frac{r_1^2}{1-r_1} - \frac{r_1^3}{3} \right).
\end{equation}
\end{theorem}

\begin{remark}
For \(\tau=0\), the bound for the radius of univalence obtained from Theorem~\ref{thm:elliptic} is weaker than that in Theorem~\ref{thm:L1}. However, both bounds are asymptotic to \(\pi/(8M)\) as \(M\to\infty\).
\end{remark}

\begin{remark}
By the upper bound in~\cite{Borovikov2026}, this asymptotic bound is sharp in the harmonic case.
\end{remark}

\begin{proof}
By Lemma~\ref{lem:L1-bound}, we may take \(\Psi=M\Phi\) in Lemma~\ref{lem:general}, where
\[
\Phi(s)=4\frac{2s-s^2}{(1-s)^2}-4s^2,\qquad 0\le s\le1/2.
\]
The equation \(M\Phi(r)=\pi\) reduces to~\eqref{eq:L1-radius-equation}. Since
\[
\Phi'(s)=8\left(\frac{1}{(1-s)^3}-s\right)>0,\qquad 0<s<1,
\]
and \(M\Phi(1/2)=11M>\pi\), this equation has a unique root \(r_1\in(0,1/2)\). Hence \(f\) is univalent in \(\mathbb D_{r_1}\). The covering radius given by Lemma~\ref{lem:general} is
\[
R_1=r_1-\frac M\pi\int_0^{r_1}\Phi(s)\,ds
=r_1-\frac{4M}{\pi}\left(\frac{r_1^2}{1-r_1}-\frac{r_1^3}{3}\right),
\]
as claimed.
\end{proof}

\begin{remark}\label{rem:ponnusamy}
Estimating the terms in the expansion of \(B_0\) separately would give the normalized majorant
\[
\widetilde\Phi(s)=\frac{4M}{\pi}\frac{2s-s^2}{(1-s)^2}.
\]
The equation \(\widetilde\Phi(r)=1\) yields precisely the bound \(r_{\mathrm{KPV}}\) of~\cite{KalajPonnusamyVuorinen2014}. By Lemma~\ref{lem:two-harmonics}, the improved majorant satisfies
\[
\frac M\pi\Phi(s)=\widetilde\Phi(s)-\frac{4M}{\pi}s^2<\widetilde\Phi(s),\qquad 0<s\le1/2.
\]
Since \(r_{\mathrm{KPV}}<1/2\) and both majorants are strictly increasing, \(r_1>r_{\mathrm{KPV}}\). The improvement in the covering radius follows from the same inequality:
\begin{align*}
R_1&=\int_0^{r_1}\left(1-\frac M\pi\Phi(s)\right)ds\\
&>\int_0^{r_{\mathrm{KPV}}}\left(1-\widetilde\Phi(s)\right)ds=R_{\mathrm{KPV}}.
\end{align*}
Thus both bounds in Theorem~\ref{thm:L1} are strictly better than the corresponding bounds in~\cite{KalajPonnusamyVuorinen2014}.
\end{remark}

\begin{theorem}\label{thm:L2}
Let \(f\) satisfy the hypotheses of Theorem~\ref{thm:L1}, and let \(r_2\in(0,1)\) be the unique root of
\begin{equation}\label{eq:L2-radius-equation}
\frac{r^2(4-3r^2+r^4)}{(1-r^2)^3} = \frac{1}{2M^2}.
\end{equation}
Then \(f\) is univalent in \(\mathbb D_{r_2}\) and \(\mathbb D_{R_2}\subset f(\mathbb D_{r_2})\), where
\begin{equation}\label{eq:R-L2-int}
R_2 = \int_0^{r_2} \left( 1- \sqrt{2}M \sqrt{ \frac{\rho^2(4-3\rho^2+\rho^4)}{(1-\rho^2)^3} } \right)d\rho.
\end{equation}
In particular,
\begin{equation}\label{eq:R-L2-bound}
R_2>r_2\mathcal F(a),
\end{equation}
where
\[
a=\frac{4(1-r_2^2)^3}{4-3r_2^2+r_2^4},
\qquad
\mathcal F(a)=1-\frac{1-a^{3/2}}{3(1-a)}.
\]
\end{theorem}

\begin{proof}
By Lemma~\ref{lem:L2-bound}, we may take
\[
\Psi(s)=\sqrt{2}\,\pi M\sqrt{S(s)},\qquad
S(s)=\frac{s^2(4-3s^2+s^4)}{(1-s^2)^3},
\]
in Lemma~\ref{lem:general}. The function \(S\) is strictly increasing from \(0\) to \(+\infty\) on \([0,1)\), since
\[
S'(s)=\frac{4s(2+s^2)}{(1-s^2)^4}>0,\qquad 0<s<1.
\]
Consequently, \(\Psi(r)=\pi\) has a unique root \(r=r_2\), characterized by~\eqref{eq:L2-radius-equation}. Both assertions now follow from Lemma~\ref{lem:general}.

To obtain an explicit lower bound for the integral, write \(r=r_2\) and use \(2M^2S(r)=1\) to get
\[
\frac{R_2}{r}=\int_0^1\left(1-\sqrt{\frac{S(rt)}{S(r)}}\right)dt.
\]
The power series for \(S\) gives, for \(0<t<1\),
\[
S(rt)=4r^2t^2+\sum_{n=2}^\infty(n+1)^2r^{2n}t^{2n}
<4r^2t^2+t^4(S(r)-4r^2).
\]
Setting \(a=4r^2/S(r)\), we obtain
\[
\frac{R_2}{r}>\int_0^1\left(1-t\sqrt{a+(1-a)t^2}\right)dt
=1-\frac{1-a^{3/2}}{3(1-a)}.
\]
This is~\eqref{eq:R-L2-bound}.
\end{proof}

\begin{remark}\label{rem:comparison}
Both \(r_1\) and \(r_2\) can be expressed in radicals, but the implicit formulas~\eqref{eq:L1-radius-equation} and~\eqref{eq:L2-radius-equation} are more convenient.

Figure~\ref{fig:graph_univ} compares our two bounds for the radius of univalence with Liu's bound~\cite{Liu2009}.

\begin{figure}[ht]
\centering
\includegraphics[width=0.75\linewidth]{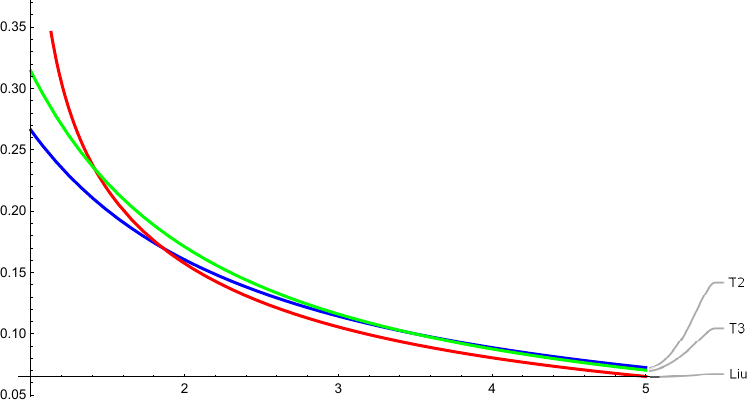}
\caption{Lower bounds for the radius of univalence: Theorem~\ref{thm:L1} (blue), Theorem~\ref{thm:L2} (green), and Liu~\cite{Liu2009} (red).}
\label{fig:graph_univ}
\end{figure}

Numerical computations show that Liu's estimate is the best of the three for \(1<M<1.41639\). Theorem~\ref{thm:L2} gives the best estimate for \(1.41639<M<3.48041\), and Theorem~\ref{thm:L1} for \(M>3.48041\).

Figure~\ref{fig:graph_pokr} gives the corresponding comparison for the covering radius, with the explicit lower bound~\eqref{eq:R-L2-bound} used in place of the integral~\eqref{eq:R-L2-int}.

\begin{figure}[ht]
\centering
\includegraphics[width=0.75\linewidth]{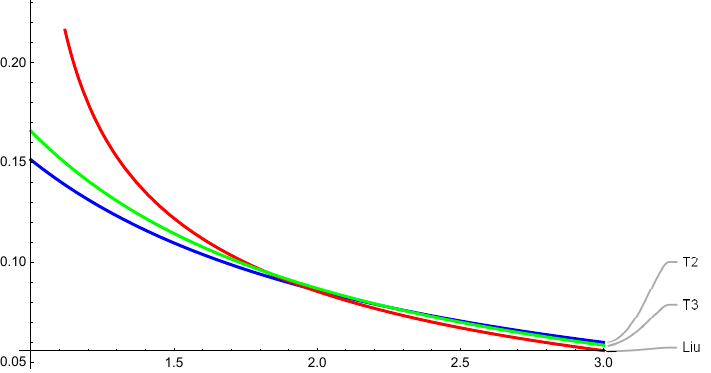}
\caption{Lower bounds for the covering radius: Theorem~\ref{thm:L1} (blue), inequality~\eqref{eq:R-L2-bound} (green), and Liu~\cite{Liu2009} (red).}
\label{fig:graph_pokr}
\end{figure}

For the covering radius, numerical computations show that Liu's estimate is the best of the three for \(1<M<1.82351\). The estimate~\eqref{eq:R-L2-bound} is better for \(1.82351<M<2.26034\), while Theorem~\ref{thm:L1} gives the best estimate for \(M>2.26034\).
\end{remark}

Finally, we consider harmonic mappings whose boundary functions have no Fourier modes of orders \(2,\ldots,K\).

\begin{theorem}\label{thm:missing}
Let \(f\) satisfy the hypotheses of Theorem~\ref{thm:L1}, and suppose that its radial boundary values \(F\) satisfy
\[
\int_0^{2\pi}F(t)e^{ikt}\,dt=0
\]
for all integers \(k\) with \(2\le|k|\le K\), where \(K\ge1\) is an integer. Set
\[
C_{K,1}=8K+16,
\qquad
M_K:=\frac{2^K\pi}{C_{K,1}}.
\]
If \(M\ge M_K\), then \(f\) is univalent in \(\mathbb D_{r_0}\), where
\begin{equation}\label{eq:r0-missing}
r_0=\left(\frac{\pi}{M C_{K,1}}\right)^{1/K}.
\end{equation}
Moreover, \(\mathbb D_{R_0}\subset f(\mathbb D_{r_0})\), where
\begin{equation}\label{eq:R0-missing}
R_0=\frac{K}{K+1}r_0.
\end{equation}
\end{theorem}

\begin{proof}
By Lemma~\ref{lem:missing-harmonics}, the hypotheses of Lemma~\ref{lem:general} hold with \(\Psi(s)=MC_{K,1}s^K\) for \(s\le1/2\). The positive root \(r_0\) of \(\Psi(r)=\pi\) is given by~\eqref{eq:r0-missing}; the assumption \(M\ge M_K\) ensures that \(r_0\le1/2\). Hence \(f\) is univalent in \(\mathbb D_{r_0}\), and the covering radius is
\[
R_0=r_0-\frac1\pi\int_0^{r_0}MC_{K,1}s^K\,ds
=r_0-\frac{r_0}{K+1}=\frac{K}{K+1}r_0.
\]
\end{proof}

\begin{remark}
For fixed \(K>1\), both bounds are of order \(M^{-1/K}\) as \(M\to\infty\), whereas those in Theorems~\ref{thm:L1} and~\ref{thm:L2} are of order \(M^{-1}\). This order is optimal. Indeed, the analytic function \(f_M(z)=z+(M-1)z^{K+1}\) satisfies the hypotheses of Theorem~\ref{thm:missing}, and its derivative vanishes at points of modulus
\[
r_* = \bigl((K+1)(M-1)\bigr)^{-1/K}\asymp M^{-1/K}.
\]
Hence the radius of univalence cannot exceed \(r_*\). Since
\[
\sup_{|z|<r_*}|f_M(z)|\le r_*+(M-1)r_*^{K+1}=\frac{K+2}{K+1}r_*
\]
for sufficiently large \(M\), the order of the covering radius is also optimal.
\end{remark}

\section*{Acknowledgments}
The author thanks K.~Yu.~Fedorovskiy for valuable discussions and comments.


\begin{thebibliography}{99}
\bibitem{Landau1926}
E.~Landau,
\emph{Der Picard--Schottkysche Satz und die Blochsche Konstante},
Sitzungsber. Preuss. Akad. Wiss. Phys.-Math. Kl. (1926), 467--474.

\bibitem{ChenGauthierHengartner2000}
H.~Chen, P.\,M.~Gauthier, W.~Hengartner,
\emph{Bloch constants for planar harmonic mappings},
Proc. Amer. Math. Soc. \textbf{128} (2000), 3231--3240.

\bibitem{DorffNowak2004}
M.~Dorff, M.~Nowak,
\emph{Landau's theorem for planar harmonic mappings},
Comput. Methods Funct. Theory \textbf{4} (2004), 151--158.

\bibitem{Grigoryan2006}
A.~Grigoryan,
\emph{Landau and Bloch theorems for harmonic mappings},
Complex Var. Elliptic Equ. \textbf{51} (2006), no.~1, 81--87.

\bibitem{Huang2008}
X.\,Z.~Huang,
\emph{Estimates on Bloch constants for planar harmonic mappings},
J. Math. Anal. Appl. \textbf{337} (2008), 880--887.

\bibitem{Liu2009}
M.-S.~Liu,
\emph{Landau's theorem for planar harmonic mappings},
Comput. Math. Appl. \textbf{57} (2009), 1142--1146.

\bibitem{KalajPonnusamyVuorinen2014}
D.~Kalaj, S.~Ponnusamy, M.~Vuorinen,
\emph{Radius of close-to-convexity and fully starlikeness of harmonic mappings},
Complex Var. Elliptic Equ. \textbf{59} (2014), no.~4, 539--552.

\bibitem{Zhu2015}
J.-F.~Zhu,
\emph{Landau theorem for planar harmonic mappings},
Complex Anal. Oper. Theory \textbf{9} (2015), 1819--1826.

\bibitem{AlluKumar2022}
V.~Allu, R.~Kumar,
\emph{Landau-Bloch type theorem for elliptic and quasiregular harmonic mappings},
J. Math. Anal. Appl. \textbf{535} (2024), 128215.

\bibitem{LiuLuoLuo2020}
M.-S.~Liu, L.-F.~Luo, X.~Luo,
\emph{Landau--Bloch type theorems for strongly bounded harmonic mappings},
Monatsh. Math. \textbf{191} (2020), 175--185.

\bibitem{FuLuo2024}
X.-L.~Fu, X.~Luo,
\emph{Landau-type theorems for some polyharmonic mappings and log-$p$-harmonic mappings},
Filomat \textbf{38} (2024), no.~4, 1203--1219.

\bibitem{AlphaHarm2024}
V.~Allu, R.~Kumar,
\emph{Landau type theorem for $\alpha$-harmonic mappings},
arXiv preprint arXiv:2406.01709 (2024).

\bibitem{Bagapsh2016}
A.~O.~Bagapsh,
\emph{The Poisson integral and Green's function for one strongly elliptic system of equations in a circle and an ellipse},
Comput. Math. Math. Phys. \textbf{56} (2016), no.~12, 2035--2042.
\bibitem{Borovikov2026}
M.~A.~Borovikov,
\emph{A counterexample to the Liu--Luo--Luo conjecture on the harmonic Landau radius},
arXiv:2609.39676 (2026).
\end{thebibliography}
\end{document}